\documentclass[11pt]{article}
\usepackage[T1]{fontenc}
\usepackage[utf8]{inputenc}
\usepackage{lmodern,microtype,amsmath,amssymb,amsthm,mathtools}
\usepackage[margin=27mm]{geometry}
\usepackage{booktabs,array,enumitem,graphicx,xcolor}
\usepackage[colorlinks=true,linkcolor=blue!45!black,citecolor=blue!45!black,urlcolor=blue!45!black]{hyperref}
\newtheorem{theorem}{Theorem}[section]
\newtheorem{proposition}[theorem]{Proposition}
\newtheorem{lemma}[theorem]{Lemma}
\newtheorem{corollary}[theorem]{Corollary}
\theoremstyle{definition}

\numberwithin{equation}{section}
\newcommand{\R}{\mathbb R}
\newcommand{\F}{\mathbb F}
\newcommand{\conv}{\operatorname{conv}}
\newcommand{\Pow}{\operatorname{Pow}}

\newcommand{\inter}{\operatorname{int}}
\newcommand{\lk}{\operatorname{lk}}
\title{Evolutopes and Critical Spheres of Convex Polytopes}
\author{Oleg R. Musin}
\date{}
\begin{document}
\maketitle
\begin{abstract}
The centers of neighboring circumcircles form the discrete evolute of a
polygon. We extend this construction to convex simplicial polytopes by
using an abstract spherical complex with a sphere-valued map. In dimension
three, an index formula relates locally extremal neighboring spheres,
ridge saddles, and oscillations around the vertices of the polytope.
Convexity forces at least two oscillations at every vertex of degree at
least four. Consequently there are at least $N+2$ distinct local extrema,
where $N$ is the number of these vertices. The formula and its terms are
independent of the interior reference point. We also give an eight-vertex
convex polytope with only two edges defining globally empty neighboring
spheres, disproving the empty-sphere part of Schatteman's claim.
In arbitrary dimension, the index formula includes contributions from
lower-dimensional faces. An adapted interpolation produces distinct
saddle spheres at codimension-three faces and gives a lower bound for
the number of original spheres with nonzero local Morse groups.
These last bounds refer to the interpolated power function. Examples
distinguish its critical spheres from locally and globally extremal
neighboring spheres.
\end{abstract}

\section{Introduction}
\subsection{A polygon and its discrete evolute}
Let $A_1,\ldots,A_m$ be the vertices of a strictly convex polygon,
listed counterclockwise. Denote by $C_i$ the center of the circle through
$A_{i-1},A_i,A_{i+1}$, with cyclic subscripts. The closed polygonal line
\[
 \mathcal E=C_1C_2\cdots C_mC_1
\]
is its \emph{discrete evolute}, or perpendicular bisector evolute
($\mathcal P$-evolute) in the terminology of \cite{AFITT}. Evolutes of
spatial polygons formed from consecutive osculating spheres were studied
in \cite{FuchsTabachnikov}. Each segment $C_iC_{i+1}$ lies on the
perpendicular bisector of the original side $A_iA_{i+1}$. The evolute may cross itself, and its
turning records changes in the neighboring circles.

There are two natural ways to compare these circles: by their radii,
or by asking whether the next vertex lies inside or outside them.
The radius version, under an inward-center condition, was discussed in
\cite{Musin1997}. Containment has a useful scalar description. Fix an
interior point $o$ and, for any sphere $S$ with center $c$ and radius $R$,
write
\begin{equation}\label{eq:potential}
 h_o(S)=\Pow_S(o)=|o-c|^2-R^2.
\end{equation}
For neighboring circles, the sign of a power difference tells which
circle contains the other's extra vertex. Under the inward-center
condition, radius order is the reverse of power order, so their extrema
occur at the same vertices.

Assume that no four consecutive vertices are concyclic. Let $N_{\rm ext}$
be the number of strict local extrema of the cyclic sequence
$h_o(S_1),\ldots,h_o(S_m)$. With counterclockwise turning taken positive,
the index formula is
\begin{equation}\label{eq:planar-intro}
 \boxed{\displaystyle N_{\rm ext}=2-2\operatorname{rot}(\mathcal E).}
\end{equation}
Here $\operatorname{rot}$ is the total signed turning of the tangent,
divided by $2\pi$, not the winding number about a point. The convention
$d=-\operatorname{rot}(\mathcal E)$ gives $N_{\rm ext}=2d+2$, as in the
planar discussion in \cite{Musin1997}. Together with the four-vertex
theorem, this gives $\operatorname{rot}(\mathcal E)\leq-1$. We give a direct proof for power
comparisons in Section~\ref{sec:planar-proof}.

\begin{figure}[htbp]
\centering\includegraphics[width=\linewidth]{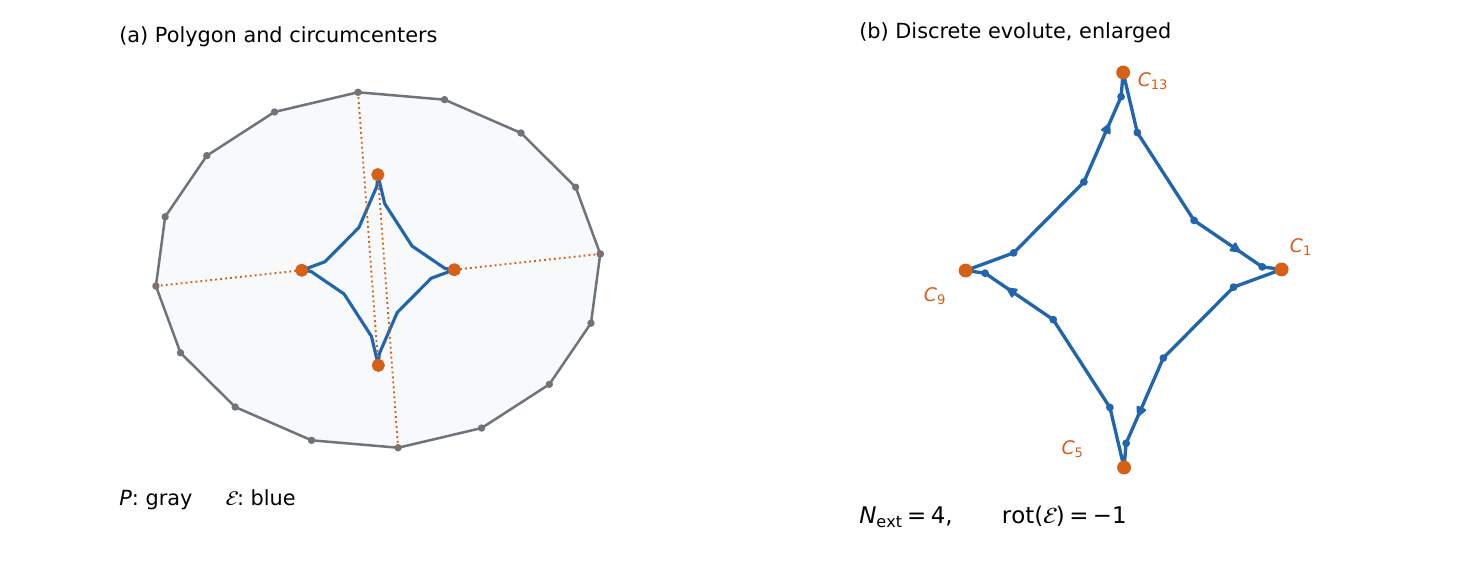}
\caption{A convex sixteen-gon and its discrete evolute. The orange points
are the four extremal circumcenters; the dotted segments join them to
the corresponding polygon vertices. The centers satisfy the inward-center
condition, so these are also the four radius extrema. Traversing the
polygon counterclockwise gives $\operatorname{rot}(\mathcal E)=-1$.
The drawing uses rational coordinates, checked exactly.}
\label{fig:planar}
\end{figure}

In higher dimensions, neighboring spheres are defined by pairs of
facets sharing a ridge. We organize these spheres into an evolute and
use its index formula to count critical spheres. The graph of sphere
centers alone no longer records all the geometry.

\subsection{Three dimensions: a counterexample and an index formula}
Let $P\subset\R^3$ be a convex simplicial polytope. The two triangular
facets meeting at an edge $e$ have four vertices; their tetrahedron has
a circumsphere $S_e$. Call this sphere \emph{globally empty} if no other
vertex of $P$ lies inside it, and \emph{globally full} if every other
vertex lies inside it. Throughout the three-dimensional discussion we
exclude tetrahedra and assume that no five vertices are cospherical.

A convex simplicial $n$-polytope will be called \emph{sphere-generic}
if it is not a simplex and no $n+2$ of its vertices are cospherical.
Two distinct neighboring spheres are adjacent when they contain a common
facet. A sphere is \emph{locally empty}, respectively \emph{locally full},
if every extra vertex tested through these adjacent spheres lies outside,
respectively inside, it. Theorem~\ref{thm:power} identifies these notions
with local maxima and minima of the power potential.

Schatteman \cite{Schatteman} claimed at least three edges defining globally
empty neighboring spheres and at least three defining globally full ones.
In dimension $n$, the assertion replaces three edges by $n$ ridges.
Akopyan, Glazyrin, Musin, and Tarasov \cite[Section~6]{AGMT} identified a
crucial gap: the proposed shelling need not restrict to the lower facets
of the lifted polytope, and an auxiliary assertion about Bruggesser--Mani
ears is false. They proved the valid bounds of two different ridges of
each kind and at least $n+1$ extremal ridges in total
\cite[Theorems~7.1--7.2]{AGMT}. These statements count ridges, and several ridges may define the same
sphere.

The separate three-empty-sphere assertion is in fact false.
\begin{theorem}[Two Delaunay ears]\label{thm:counterexample}
There is a sphere-generic convex simplicial three-polytope with eight
vertices for which exactly two edges define globally empty neighboring
spheres. Its ordinary Euclidean Delaunay triangulation has exactly two
ears, each with two boundary facets.
\end{theorem}
Coordinates and a direct verification are given in
Section~\ref{sec:counterexample}. The polytope is combinatorially the
Kleetope of a tetrahedron: one vertex is placed beyond each facet of a
tetrahedron. The two empty edges are opposite edges of the original
tetrahedron. Thus the lower bound of two empty edges is sharp in dimension
three. The example also has four distinct full neighboring spheres,
represented by twelve edges.

\begin{figure}[htbp]
\centering\includegraphics[width=\linewidth]{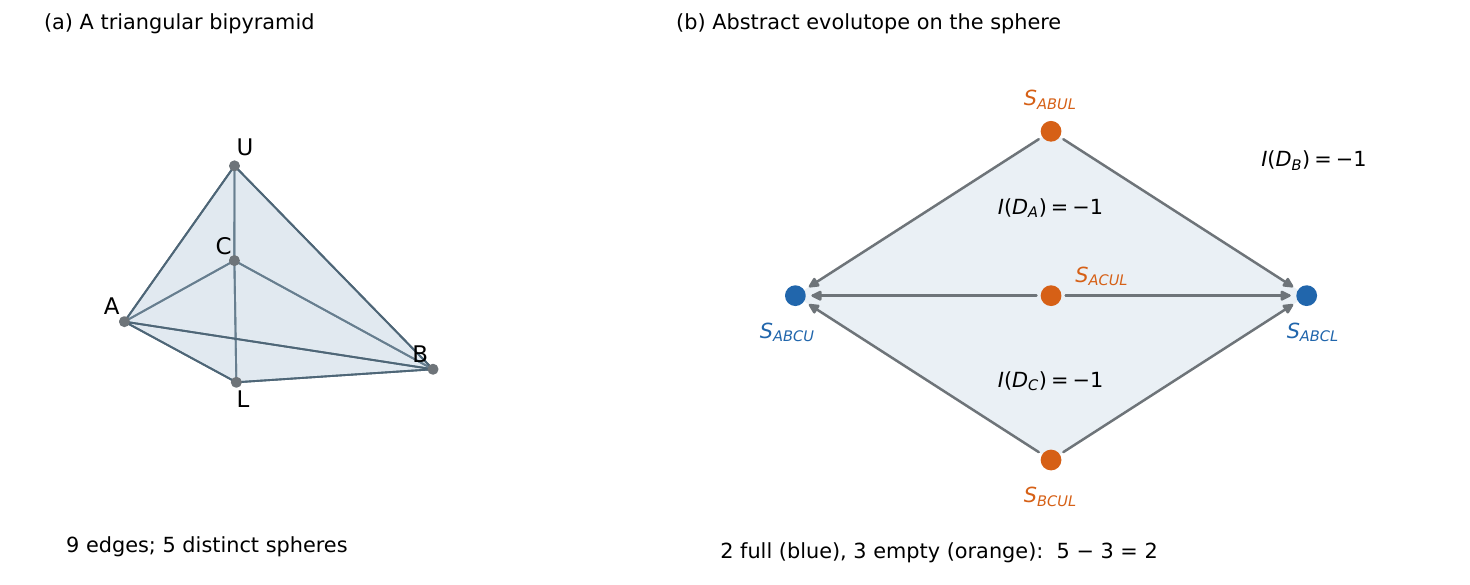}
\caption{The bipyramid and its abstract evolutope. The right panel is a
cell decomposition of $S^2$, with the exterior quadrilateral also filled.
It is not the spatial arrangement of the circumcenters. Its five sphere
vertices are extrema, each of index $+1$; its three faces have index $-1$.
Arrows follow decreasing power.}
\label{fig:bipyramid}
\end{figure}

The distinction between edges and spheres matters also in the opposite direction. The triangular bipyramid
in Figure~\ref{fig:bipyramid} has nine edges but only five distinct
neighboring spheres: three empty and two full. Each full sphere occurs
on three edges. This bipyramid by itself does not contradict Schatteman's edge count;
it does rule out a universal claim of three \emph{distinct} full spheres
under these assumptions. Exact coordinates are given in
Section~\ref{sec:examples}.

\begin{samepage}
Our results concern local sphere comparisons and the geometry that
completes them to a spherical complex. Two sphere labels are adjacent
when they share an original facet. At an original vertex $v$, the
incident edge spheres form a polygon $D_v$ in the abstract carrier.
This polygon must be retained even when its center image overlaps
itself. Constant triangles at degree-three vertices can be collapsed;
the resulting carrier $\mathcal E(P)$ is a cellulated two-sphere with
one vertex for each distinct neighboring sphere.
\end{samepage}

Give its vertices the power values \eqref{eq:potential}. At a sphere
vertex $x$, let $r_x$ count alternations between higher and lower
neighbors in their cyclic order. Around $D_v$, let $s_v$ count cyclic
local maxima, equivalently cyclic local minima. The indices are
\begin{equation}\label{eq:surface-intro}
 I(x)=1-\frac{r_x}{2},\qquad I(D_v)=1-s_v.
\end{equation}
A sphere vertex has index $+1$ at an extremum, $-1$ at a saddle with
four alternating neighbors, and zero otherwise. The triangular cells
coming from facets have index zero. Convexity forces $s_v\geq2$ whenever
$\deg v\geq4$; this is the geometric ingredient behind the following result.

\begin{theorem}[Three-dimensional index formula]\label{thm:main}
Let $P\subset\R^3$ be a convex simplicial polytope other than a
tetrahedron, with no five cospherical vertices. Let $E$ count its distinct
locally empty or locally full neighboring spheres. A \emph{ridge saddle}
is a sphere vertex with four neighbors alternating between higher and
lower power in the cyclic order of the reduced carrier. Let $S$ count
these saddles, and let $N$ count the vertices of $P$ of degree at least
four. Then
\begin{equation}\label{eq:main}
 \boxed{\displaystyle E-S=2+\sum_{\deg v\geq4}(s_v-1),\qquad s_v\geq2.}
\end{equation}
Consequently,
\begin{equation}\label{eq:bound}
 E\geq N+2+S.
\end{equation}
All spheres in these counts are geometrically distinct. The quantities
$E,S,s_v$ and the indices are independent of $o\in\inter P$.
\end{theorem}

\begin{corollary}\label{cor:bounds}
There are at least five locally extremal neighboring spheres, and at
least six unless $P$ is a combinatorial triangular bipyramid. If $P$
has no vertex of degree three, there are at least $f_0(P)+2\geq8$.
\end{corollary}

In particular, $E\geq f_0(P)-f_0^{(3)}(P)+2$, where $f_0^{(3)}$ counts
the degree-three vertices. Global extrema are local extrema, but the
converse can fail even for every globally mixed sphere: all ten distinct
neighboring spheres in Theorem~\ref{thm:counterexample} are locally
extremal, while only six are globally empty or full.

The face terms are essential. For the asymmetric octahedron of
Section~\ref{sec:octa}, all twelve neighboring spheres are distinct,
eight are extrema, and none is a ridge saddle. Its six vertex polygons
supply index $-1$ each, giving $8-6=2$. Filling each polygon by a cone
with a suitably averaged sphere label produces six saddle points of
the extended family. This explains both the usefulness and the limit
of a Morse argument: it counts critical data on the completed carrier,
including spheres added inside its cells.

\subsection{Evolutopes in arbitrary dimension}
For a full-dimensional convex simplicial $n$-polytope $P$, a
\emph{ridge} is an $(n-2)$-face $K$. Its two incident facets determine
an $n$-simplex $T_K$ and a circumsphere $S_K$. Their centers carry natural
incidences, but need not form an embedded complex: all centers associated
with the ridges of one facet lie on a single normal line. We therefore
use an abstract spherical carrier with a sphere-valued map, and call
this pair an \emph{evolutope}.

The medial triangulation $\mathcal T(P)$ has a vertex $r_K$ for each
ridge and a vertex $x_H$ for each nonempty face $H$ of dimension at most
$n-3$. It is a PL $(n-1)$-sphere. At $x_H$, we interpolate the
coefficients of the incident spheres with strictly positive weights.
The resulting sphere passes through the vertices of $H$, and its power
is the same weighted average of their powers.

For a fixed interpolation, let $L_z^-$ be the part of the link of $z$
spanned by vertices of lower power. The local index and its balance are
\begin{equation}\label{eq:intro-euler}
 I(z)=1-\chi(L_z^-),\qquad
 \sum_z I(z)=\chi(S^{n-1})=1+(-1)^{n-1}.
\end{equation}
Section~\ref{sec:localmorse} expresses each added-face contribution as
$(1-\chi(A_H))(1-\chi(B_H))$, separating the faces containing $H$ from
those contained in $H$. These are Euler indices on the abstract carrier.
They should be distinguished from the turning index of the planar
center image in \eqref{eq:planar-intro}. In dimension three the relation
to \eqref{eq:surface-intro} is an explicit transfer of indices between
boundary vertices and filled faces (Section~\ref{sec:recovery}).

Convexity gives four extrema in every nontriangular codimension-three
link. Choosing the interpolation near its second local minimum creates
one saddle sphere there. A further control of the lower faces and of
the multiplicity at ridge vertices yields a bound for distinct spheres.

\begin{theorem}[Distinct critical spheres for an adapted evolutope]
\label{thm:introconvex}\label{thm:distinctbound}
Let $P\subset\R^n$, $n\geq3$, be a full-dimensional convex simplicial
polytope, not a simplex, with no $n+2$ cospherical vertices and with
pairwise distinct neighboring spheres. Fix a coefficient field $\F$ and
a generic interior point $o$, separating the powers of distinct spheres.
Put $N=f_{n-3}(P)$. There are strictly positive adapted interpolation
weights for which the number $R$ of original sphere labels with nonzero
local Morse groups over $\F$ satisfies
\begin{equation}\label{eq:Rbound}
 R\geq2+\left\lceil\frac{N}{n-2}\right\rceil.
\end{equation}
There are also $N$ distinct additional critical spheres, one through
exactly the original vertices of each $(n-3)$-face, each with one Morse
generator in degree $n-2$. Thus the total number of distinct critical
sphere labels, counting both original and added labels, is at least
\begin{equation}\label{eq:totalbound}
 N+2+\left\lceil\frac{N}{n-2}\right\rceil.
\end{equation}
\end{theorem}

For example, the bound on original spheres is
$2+\lceil f_1(P)/2\rceil$ in dimension four and
$2+\lceil f_2(P)/3\rceil$ in dimension five. The weights and the point
$o$ are part of this construction. For $n\geq4$, the counted spheres
need not be local extrema of the ridge graph. Section~\ref{sec:ridgecriterion}
describes them by their lower links and shows that, for fixed $o$, the
counts are constant within the adapted class of weights. Arithmetic
averaging gives a different interpolation; examples of both appear in
Section~\ref{sec:higher-examples}.

\subsection{The role of Morse theory}
The geometric arguments use sphere powers, vertex figures, and the
lower and upper triangulations of a lifted polygon. Morse theory enters
when these local arguments are combined on the spherical carrier.
At a vertex $z$, the change in topology is measured by the reduced
homology of its lower link. Section~\ref{sec:chain} assembles these groups
into a chain complex with the homology of $S^{n-1}$, by cancellation
within the simplicial chain complex. The resulting Morse relations
give the counting inequalities used in
Theorem~\ref{thm:distinctbound}. Several generators may occur at one
sphere, so a further local multiplicity bound is needed to count
distinct spheres.

Sections~\ref{sec:power} and~\ref{sec:medial} develop the
three-dimensional theory. Section~\ref{sec:triangulation} constructs the
carrier in every dimension. Section~\ref{sec:localmorse} proves the index
and Morse formulas, including equal-height regions, and compares the
cellular and PL indices in dimension three. The adapted interpolation
and its bounds are proved in Section~\ref{sec:convexity}; the last
section gives examples.

\section{Geometric tools: sphere comparisons and convexity}\label{sec:power}
\subsection{The normal line of a facet}
Every ridge has $n-1$ vertices. Adding the two opposite facet vertices
gives $n+1$ affinely independent points: the two distinct supporting
hyperplanes of the incident facets are not the same hyperplane.
More explicitly, the second opposite vertex lies strictly on the inner
side of the supporting hyperplane of the first facet.
Consequently $T_K$ and $S_K$ are well defined.

For a facet $F$, let $q_F$ and $\rho_F$ be its circumcenter and
circumradius in $\operatorname{aff}F$, and let $\nu_F$ be its outward
unit normal. Every sphere through the vertices of $F$ has the form
\begin{equation}\label{eq:normal}
 c=q_F+t\nu_F,\qquad R^2=\rho_F^2+t^2.
\end{equation}
Indeed, equality of the squared distances to the vertices of $F$
forces the projection of $c$ to $\operatorname{aff}F$ to equal $q_F$.
This proves, in particular, the collinearity of all $c_K$ with $K\subset F$.
For $n=3$ a triangular facet therefore gives a triangle of abstract
incidences whose center image is contained in a line.

\subsection{A global potential for containment comparisons}
Let $d_F(x)=(x-q_F)\cdot\nu_F$ be the signed distance to the facet
hyperplane. It is strictly negative for $o\in\inter P$ and for every
vertex of $P$ outside $F$.

\begin{theorem}[Power comparison]\label{thm:power}
Let $S,S'$ be neighboring spheres containing the vertices of the same
facet $F$. Let $a'$ be the vertex of $S'$ outside $F$. Then
\begin{equation}\label{eq:power-identity}
 \Pow_S(a')=
 \frac{d_F(a')}{d_F(o)}\bigl(h_o(S)-h_o(S')\bigr).
\end{equation}
If $S\ne S'$, both sides are nonzero and the ratio is positive.
\end{theorem}
\begin{proof}
Write the centers as $q_F+t\nu_F$ and $q_F+t'\nu_F$.
Using \eqref{eq:normal},
\[
 \Pow_S(x)=|x-q_F|^2-\rho_F^2-2t\,d_F(x).
\]
Since $\Pow_{S'}(a')=0$, we get
\[
 \Pow_S(a')=2d_F(a')(t'-t),\qquad
 h_o(S)-h_o(S')=2d_F(o)(t'-t).
\]
Distinct spheres through $F$ have different parameters $t$.
\end{proof}

Let $G(P)$ have one vertex for each distinct neighboring sphere. Join
two vertices when the two spheres contain a common boundary facet.
Orient an edge from the larger value of $h_o$ to the smaller one.
Theorem~\ref{thm:power} shows that the orientation is independent of
$o\in\inter P$. The strictly decreasing potential along each oriented
edge makes this orientation acyclic. Ties between nonadjacent
spheres cause no difficulty. If desired, choosing $o$ outside finitely
many radical hyperplanes makes all distinct sphere values different.

We call a sphere \emph{locally empty} when every extra vertex tested
across one of these facet comparisons is outside it, and \emph{locally
full} when every such vertex is inside it. Locally empty spheres are
exactly the local maxima of $h_o$; locally full spheres are the local
minima. Globally empty or full neighboring spheres satisfy the
corresponding local condition. The converse is not part of the theorem.

\subsection{Comparison with circumradii}
For two spheres sharing $F$, \eqref{eq:normal} gives
\begin{equation}\label{eq:radius-power}
 R^2-(R')^2=(t+t')(t-t'),\qquad
 h_o(S)-h_o(S')=-2d_F(o)(t-t').
\end{equation}
Thus radius comparison and containment comparison need not agree.

\begin{corollary}[An inward-center condition]\label{cor:radius}
Suppose that for every incidence $K\subset F$, the center $c_K$ lies
in the closed inner half-space of the supporting hyperplane of $F$.
For any two distinct adjacent spheres, radius order is the reverse of
power order. Hence the radius and power functions have the same local
extrema, with minima and maxima interchanged.
\end{corollary}
\begin{proof}
The hypothesis says $t,t'\leq0$. Since $t\ne t'$, their sum is negative.
The signs in \eqref{eq:radius-power} are therefore opposite.
\end{proof}
This condition is a higher-dimensional version of requiring the planar
circumcenters to lie inside their vertex angles. Without it, equal
radii can even occur for two distinct adjacent spheres with opposite
normal parameters.

\subsection{The planar turning formula}\label{sec:planar-proof}
\begin{proposition}\label{prop:planar-index}
For a counterclockwise strictly convex polygon with no four consecutive
vertices concyclic, the power extrema satisfy \eqref{eq:planar-intro}.
\end{proposition}
\begin{proof}
Let $n_i$ be the inward unit normal to $A_iA_{i+1}$ and write
$C_{i+1}-C_i=\lambda_i n_i$. The coefficient $\lambda_i$ is nonzero.
Since the two circles have a common point on this side,
\[
 h_o(S_{i+1})-h_o(S_i)
   =-2\lambda_i\,(o-A_i)\cdot n_i.
\]
The last scalar product is positive. Thus $C_i$ is a power extremum
exactly when $\lambda_{i-1}$ and $\lambda_i$ have opposite signs.
Let $\alpha_i\in(0,\pi)$ be the exterior angle of the original polygon
at $A_i$. The principal signed turn of the evolute at $C_i$ equals
$\alpha_i$ when the two signs agree and $\alpha_i-\pi$ otherwise.
Summing and using $\sum_i\alpha_i=2\pi$ gives
$2\pi\operatorname{rot}(\mathcal E)=2\pi-\pi N_{\rm ext}$.
\end{proof}

This proof needs no radius assumption. Corollary~\ref{cor:radius}
identifies the same extrema with radius extrema when its additional
condition holds. A lifted-polygon argument below also gives at least
two power maxima and two power minima when no four polygon vertices
are concyclic.

\subsection{Affine interpolation of spheres}
Represent a sphere by its coefficient pair $\sigma=(c,b)$:
\begin{equation}\label{eq:coeff}
 \phi_\sigma(x)=|x|^2-2c\cdot x+b,
 \qquad b=|c|^2-R^2.
\end{equation}
The following observation will be used for all the carrier constructions
and all subsequent choices of interpolation weights.

\begin{lemma}[Affine sphere interpolation]\label{prop:real-spheres}
\label{lem:affine}
Let $\sigma_1,\ldots,\sigma_q$ be coefficients of spheres through a
common point $a$. Every convex combination is a real sphere, possibly
of radius zero, through $a$; its power at any fixed $o$ is the same
combination of their powers. If the powers are not all equal, every
number strictly between their minimum and maximum is realized by
strictly positive weights.

More generally, suppose their coefficient hull has full dimension in
the affine space $V$ of spheres through a fixed point set. Let $h$ be a nonconstant affine function
on $V$, and let $Z_1,\ldots,Z_s$ be proper affine hyperplanes in $V$.
Except for finitely many levels, every height strictly between the
extreme values can be realized by positive weights with coefficient
pair outside $\bigcup_i Z_i$.
\end{lemma}
\begin{proof}
The affine relation $b=2c\cdot a-|a|^2$ survives convex combinations.
It gives $R^2=|c-a|^2\geq0$. The power
$|o|^2-2c\cdot o+b$ is affine in the coefficients.
For an interior height, first give every coefficient a sufficiently
small positive weight and then distribute the remaining weight between
a minimum and a maximum. Equivalently, positive combinations fill the
relative interior of the coefficient hull.

A height strictly between the extremes intersects this relative
interior in a relatively open subset of the level hyperplane. Such a
slice is contained in a given $Z_i$ only if that hyperplane is the
level hyperplane itself; this excludes at most one height per $Z_i$.
At every other level a finite union of proper hyperplanes cannot cover
the open slice. This proves the final assertion.
\end{proof}

For a nonempty face $H$, the coefficient pairs of spheres through its
vertices form an affine space of dimension $n-\dim H$. This follows
from the $\dim H+1$ independent equations
$b=2c\cdot a-|a|^2$. Contact with another original vertex is a proper
affine hyperplane in this space, since that vertex is outside
$\operatorname{aff}H$.

\subsection{The common convexity argument}
\begin{lemma}[Ears of a lifted polygon]\label{lem:lifted-ears}
Let $b_1,\ldots,b_q$ be a strictly convex polygon, $q\geq4$, with
heights $z_i$ such that no four lifted points $(b_i,z_i)$ are coplanar.
Let $L_i$ be the affine function interpolating the three consecutive
heights $z_{i-1},z_i,z_{i+1}$. For any interior point $b_*$, the cyclic
sequence $L_i(b_*)$ has at least two strict local minima and two strict
local maxima.
\end{lemma}
\begin{proof}
The lower and upper faces of the lifted convex hull project to
triangulations of the polygon. Each has at least two ears, the classical two-ears property
\cite{Meisters}: its dual
graph is a tree with at least two vertices and hence at least two
leaves. Every ear has vertices $b_{i-1},b_i,b_{i+1}$.

If $L_i$ is a lower ear plane, $L_i-L_{i+1}$ vanishes on the boundary
edge $b_ib_{i+1}$ and is negative at $b_{i+2}$. The polygon interior is
on the same side of that line, so $L_i(b_*)<L_{i+1}(b_*)$. Comparing on
the other boundary edge gives $L_i(b_*)<L_{i-1}(b_*)$. Upper ears give
the reverse inequalities. The two triangulations therefore supply two
extrema of each kind.
\end{proof}

For a planar polygon take $b_i=A_i$ and $z_i=|A_i|^2$. Its neighboring
circle has power $|x|^2-L_i(x)$. Lemma~\ref{lem:lifted-ears} recovers
the containment form of the four-vertex theorem. If only consecutive
quadruples are assumed nonconcyclic, a small generic perturbation
preserves all adjacent power comparisons and gives the same conclusion.
This is the lower/upper
Delaunay lifting mechanism used in \cite[Section~4]{AGMT}; see also
\cite{Tabachnikov}. The next section uses
the same lemma on a vertex figure; later we use it on a quotient
vertex figure in arbitrary dimension.

\section{The spherical complex in dimension three}\label{sec:medial}
\subsection{The medial carrier and repeated spheres}
For a simplicial three-polytope, use its usual medial cell decomposition:
put one vertex $[e]$ on each original edge, join the three vertices in
each triangular facet, and fill the polygon around every original
vertex. This gives a regular cell decomposition $\mathcal A(P)$ of
$S^2$. Its faces are of two types:
\begin{itemize}[nosep]
\item a triangle $\Delta_F$ for each original facet $F$;
\item a polygon $D_v$ of length $\deg(v)$ for each original vertex $v$.
\end{itemize}
Label $[e]$ by $S_e$ and map it to $c_e$. The triangles $\Delta_F$ map
to lines. The polygons can be filled by coefficient interpolation using
Lemma~\ref{lem:affine}. This keeps a sphere-valued map even when its
center image collapses a cell.

\begin{lemma}[Classification of repetitions]\label{lem:repetitions}
For a sphere-generic three-polytope other than a tetrahedron, a
neighboring sphere is represented either by one edge or by exactly
the three edges incident to a vertex of degree three. The degree-three
vertices are pairwise nonadjacent.
\end{lemma}
\begin{proof}
Equal neighboring spheres have the same four vertices, since five
cospherical vertices are excluded. Let $T$ be their tetrahedron and
let $b$ of its facets be facets of $P$. Every pair of these facets
gives an edge representing the same sphere. Here $b\geq2$ and $b\leq3$:
if all four facets were boundary facets, their sphere of triangles
would be the entire connected boundary of $P$.
For $b=2$ there is one edge. For $b=3$ the three facets meet at a
vertex $v$ and form the whole triangular cycle in its link. Its link
cannot have additional edges, so $\deg(v)=3$. Conversely, the three
edges at a degree-three vertex plainly give this same tetrahedron.

If two degree-three vertices $v,w$ were adjacent, the two facets at
their edge would have opposite vertices $a,b$. Their remaining
incident facets would be $vab$ and $wab$. These four triangles would
form the entire boundary of a tetrahedron, contrary to the assumption.
\end{proof}

\subsection{The reduced medial carrier}
For every degree-three vertex $v$, the triangle $D_v$ has one constant
sphere label. These closed triangles are pairwise disjoint by
Lemma~\ref{lem:repetitions}. Collapse each to a point. Each incident
triangle $\Delta_F$ then becomes a digon; remove this redundant digon
by identifying its two boundary arcs. This is the elementary
simplification of a surface cell decomposition obtained by contracting
a facial triangle and suppressing the resulting digons. Locally each
operation replaces a disk by a disk, so the underlying surface remains
$S^2$.

Equivalently, the resulting cells can be specified directly. Their
vertices are the distinct neighboring spheres. The two-dimensional
cells are the polygons $D_v$ for $\deg(v)\geq4$, together with the
triangles $\Delta_F$ whose three sphere labels are distinct. Consecutive
labels give their edges; a facet with only two distinct labels gives
one edge and no two-cell. Each resulting edge has two incident faces.
We denote this regular spherical cell decomposition by $\mathcal E(P)$.

There are no multiple edges: two distinct neighboring spheres cannot
contain two distinct original facets, since their union has at least
four vertices and sphere genericity would force the same defining
tetrahedron and the same sphere. Its one-skeleton is therefore exactly
$G(P)$ from Section~\ref{sec:power}. Each
vertex has degree at most four: before the simplifications every
medial vertex had degree four; a collapsed triangle gives a vertex
of degree three; suppressing digons only lowers degrees. The surviving
polygons $D_v$ have distinct vertex labels. Indeed, a repeated sphere
comes from the three edges at a degree-three vertex $w$, and at most
one of those edges is incident to another fixed vertex $v$.

The center map can be retained through these simplifications. It is
constant on each collapsed $D_v$, and each suppressed digon comes from
a triangle with labels $(c,c,c')$ whose image is a segment. Alternatively,
the same coefficient interpolation defines a center map directly on
the reduced cells.

\subsection{Cellular indices}\label{sec:surface-index}
Let a regular cell decomposition of $S^2$ carry real vertex values
which differ across every edge. For a vertex $x$, let $r_x$ be the
number of changes between higher and lower neighbors as its link is
traversed; the cyclic order is supplied by the regular surface cellulation. For a face $D$, let $2s_D$ be the number of local extrema
of the cyclic boundary values. Define
\[
 I(x)=1-\frac{r_x}{2},\qquad I(D)=1-s_D.
\]

\begin{lemma}[Cellular index identity]\label{lem:index}
\begin{equation}\label{eq:cellular}
 \sum_x I(x)+\sum_D I(D)=2.
\end{equation}
\end{lemma}
\begin{proof}
At every vertex--face corner, exactly one of two things occurs: the
two boundary neighbors are on opposite sides of the value at $x$, or
$x$ is a boundary extremum for that face. Thus
\[
 \sum_x r_x+\sum_D 2s_D=2f_1.
\]
Subtracting half this equality from $f_0+f_2$ gives
\eqref{eq:cellular} by Euler's formula.
\end{proof}

Apply this identity to $\mathcal E(P)$ with the power potential.
Every triangle has $s_D=1$ and contributes zero. Since the valence
at every sphere vertex is at most four, its index is $1$ at a local
extremum, $-1$ at a ridge saddle, and $0$ otherwise. Therefore
\begin{equation}\label{eq:index-unproved-bound}
 E(P)-S(P)+\sum_{v\in V_{\geq4}(P)}(1-s_v)=2.
\end{equation}
It remains to prove $s_v\geq2$. All comparisons entering $E$, $S$, and
$s_v$ are between spheres sharing an original facet. Their signs are
independent of $o$ by Theorem~\ref{thm:power}, proving the invariance
asserted in Theorem~\ref{thm:main}.

\subsection{Reduction at a vertex to a lifted polygon}
\begin{theorem}[Four extrema around a vertex]\label{thm:vertexfigure}
Let $P\subset\R^3$ be convex, simplicial, and sphere-generic, and let
$o\in\inter P$. If $v$ is a vertex of degree $q\geq4$, the cyclic sequence of powers
of the neighboring spheres associated with the edges incident to $v$
has at least two strict local maxima and two strict local minima.
\end{theorem}
\begin{proof}
Translate $v$ to the origin. Let $a_1,\ldots,a_q$ be its neighboring
vertices in cyclic order, and choose a linear functional $\ell$ that
is positive on every other vertex of $P$. Put
\begin{equation}\label{eq:projective}
 b_i=\frac{a_i}{\ell(a_i)},\qquad
 z_i=\frac{|a_i|^2}{\ell(a_i)}.
\end{equation}
The points $b_i$ are the vertices, in order, of the convex polygon
obtained by intersecting the tangent cone at $v$ with $\ell=1$.
For $o\in\inter P$, the point $b_*=o/\ell(o)$ is interior to this polygon.

The sphere associated with the edge $va_i$ passes through
$0,a_{i-1},a_i,a_{i+1}$. Its equation is
$|x|^2-2c_i\cdot x=0$. Thus the affine function on $\ell=1$
\[
 L_i(b)=2c_i\cdot b
\]
interpolates the heights $z_{i-1},z_i,z_{i+1}$, and
\begin{equation}\label{eq:localheight}
 h_o(S_{va_i})=|o|^2-\ell(o)L_i(b_*).
\end{equation}
No four lifted points $(b_i,z_i)$ are coplanar. Otherwise their plane
would give a linear function $2c\cdot b$ on $\ell=1$ and hence a sphere
$|x|^2-2c\cdot x=0$ through these four neighbors and $v$.

Lemma~\ref{lem:lifted-ears} gives two strict extrema of each kind for
$L_i(b_*)$. Equation~\eqref{eq:localheight} reverses the order, proving
the assertion for the sphere powers.
\end{proof}

Equations~\eqref{eq:index-unproved-bound} and
Theorem~\ref{thm:vertexfigure} prove Theorem~\ref{thm:main}.

\begin{proof}[Proof of Corollary~\ref{cor:bounds}]
If there are degree-three vertices, their three neighbors all have
degree at least four by Lemma~\ref{lem:repetitions}. Hence $N(P)\geq3$.
If $N(P)=3$, every degree-three vertex is adjacent to the same three
vertices. There can be at most two such vertices, since three would
give a $K_{3,3}$ subgraph of the planar graph of $P$. The only
non-tetrahedral possibility is the triangular bipyramid.
Thus $N(P)\geq4$ otherwise.

If there are no degree-three vertices, $N(P)=f_0(P)$ and
$4f_0\leq2f_1=6f_0-12$, so $f_0\geq6$. The claimed bounds now follow
from \eqref{eq:bound}.
\end{proof}

The face term $s_v-1$ is positive at every retained original-vertex
polygon. In particular, it cannot be removed by assuming that the
neighboring spheres are all distinct.

\subsection{Exact three-dimensional examples}\label{sec:examples}
\subsubsection{A triangular bipyramid}
Consider
\[
 A=(0,0,0),\quad B=(4,0,0),\quad C=(0,3,0),\quad
 U=(1,1,2),\quad L=(1,1,-1).
\]
The line $UL$ meets the interior of $ABC$, so the convex hull is a
triangular bipyramid. Its nine edges determine only five distinct
neighboring spheres. Table~\ref{tab:bipyramid} lists exact data; the
last column is the power of the omitted fifth vertex.

\begin{table}[ht]
\centering\small
\begin{tabular}{@{}llll@{}}
\toprule
Sphere vertices & Center & $R^2$ & Omitted-vertex power\\
\midrule
$ABCU$ & $(2,3/2,-1/4)$ & $101/16$ & $-9/2$\\
$ABCL$ & $(2,3/2,2)$ & $41/4$ & $-9$\\
$ABUL$ & $(2,0,1/2)$ & $17/4$ & $9$\\
$ACUL$ & $(1/2,3/2,1/2)$ & $11/4$ & $12$\\
$BCUL$ & $(29/10,27/10,1/2)$ & $35/4$ & $36/5$\\
\bottomrule
\end{tabular}
\caption{Two full and three empty spheres of a sphere-generic bipyramid.}
\label{tab:bipyramid}
\end{table}

The two full spheres correspond to the degree-three vertices and
each represents three original edges. The other three spheres each
represent one edge. All five spheres are local extrema, and there
are no ridge saddles. The reduced graph is $K_{2,3}$; its three faces
are the quadrilaterals $D_A,D_B,D_C$. Each has $s_v=2$. Formula
\eqref{eq:main} reads $5=2+3$.

Every arrow goes from an empty sphere to a full sphere. Consequently
the reachability order complex is the graph $K_{2,3}$ itself, with
\[
 \beta_0=1,\qquad\beta_1=2,\qquad\chi=-1.
\]
Thus the directed sphere graph alone cannot replace the filled spherical
carrier in an Euler or Morse argument.

\subsubsection{An octahedron with no ridge saddles}\label{sec:octa}
Consider the convex hull of
\[
 (2,0,0),\ (-1,0,0),\ (0,3,0),\ (0,-1,0),\ (0,0,5),\ (0,0,-1).
\]
Its combinatorial type is an octahedron. The origin is interior.
If a sphere contains both endpoints of one coordinate axis, its
constant coefficient $b$ in \eqref{eq:coeff} equals minus the product
of their positive lengths. These three products are $2,3,5$.
Any five of the six vertices contain two complete axis pairs, so
the unequal products exclude five cospherical vertices.

There are twelve distinct neighboring spheres. Their powers at the
origin split into three groups of four:
\begin{center}
\begin{tabular}{@{}llll@{}}
\toprule
Complete axis pair & $h_0$ & Global type & Cellular type\\
\midrule
$x$-axis & $-2$ & empty & local maximum\\
$y$-axis & $-3$ & mixed & regular\\
$z$-axis & $-5$ & full & local minimum\\
\bottomrule
\end{tabular}
\end{center}
For a sphere with complete-axis product $\alpha$, the power at an
omitted opposite endpoint on another axis has the sign of
$\alpha'-\alpha$, where $\alpha'$ is the product on that other axis.
This verifies the global types in the table.

At each middle-valued sphere, the two lower neighbors are consecutive
in its link, as are the two higher neighbors. Its index is zero, not
$-1$. Hence $E=8$ and $S=0$. Every original vertex has degree four;
the four powers around it alternate between two levels, so all six
original-vertex polygons have index $-1$. Thus
\[
 8-6=2.
\]
This attains \eqref{eq:bound} with $N=6$. Small sufficiently generic
perturbations preserve all these strict edge comparisons, so the
absence of ridge saddles is not caused by the ties between
nonadjacent spheres.

\subsection{Two empty edges and Delaunay ears}\label{sec:counterexample}
Lift each vertex $a$ of $P$ to $\widehat a=(a,|a|^2)\in\R^4$.
A sphere through four vertices corresponds to the affine hyperplane
through their lifts. A fifth vertex lies inside the sphere precisely
when its lift lies below this hyperplane. Thus globally empty spheres
correspond to tetrahedra of the Delaunay triangulation, and globally full
spheres to tetrahedra of the farthest-point Delaunay triangulation.

\begin{lemma}[Counting extremal edges]\label{lem:earcount}
Let $P\subset\R^3$ be a convex simplicial polytope other than a
tetrahedron, with no five cospherical vertices. If $t_b$ counts the
tetrahedra of its Delaunay triangulation having exactly $b$ facets on
$\partial P$, then the number of edges defining globally empty
neighboring spheres is
\[
 t_2+3t_3.
\]
The same formula counts globally full edges when $t_b$ is taken from
the farthest-point Delaunay triangulation.
\end{lemma}
\begin{proof}
A neighboring tetrahedron is determined by two facets of $P$ meeting
at an edge. Conversely, any two boundary facets of a tetrahedron in
either triangulation meet at an edge of $P$ and determine its neighboring
sphere. A tetrahedron with $b$ boundary facets therefore contributes
$\binom b2$ edges. Here $b\leq3$, since four boundary facets would give
$P$ itself as a tetrahedron. Summing gives the formula.
\end{proof}

In a polygon triangulation, the dual graph is a tree and its leaves
give the ears. A tetrahedral triangulation can have cycles in its dual
graph. The following example shows that even the Delaunay condition
allows only two ears.

\begin{proof}[Proof of Theorem~\ref{thm:counterexample}]
Take the convex hull of the following points:
\[
\begin{array}{c|rrrrrrrr}
i&0&1&2&3&4&5&6&7\\\hline
x_i&0&84&6&-7&-5&-6&59&16\\
y_i&0&0&38&0&-10&51&-2&10\\
z_i&0&0&0&38&49&-8&2&-2
\end{array}
\]
Direct supporting-plane and sphere-power calculations show that all eight
points are vertices, every facet is triangular, no four vertices are
coplanar, and no five are cospherical. Writing a string of indices for
the corresponding vertex set, the only empty neighboring spheres are
$0167$ and $2345$, defined by edges $01$ and $45$. The full neighboring
spheres are $0146,0157,0345,1245$, each represented by three edges;
the remaining four neighboring spheres are mixed. The empty tetrahedra
$0167$ and $2345$ have boundary-facet pairs $016,017$ and $245,345$.
They are the only ears of the Delaunay triangulation.
\end{proof}
The vertices $0,1,4,5$ have degree six and span the original tetrahedron
in the Kleetope description. The degree-three vertices $6,7,3,2$ cap
its facets $014,015,045,145$, respectively. The empty edges $01$ and
$45$ are opposite; the four cap spheres are full.

All inequalities are strict, so the conclusion persists under small
perturbations. The Delaunay triangulation has fifteen tetrahedra: five
with no boundary facets, eight with one, and two with two. There are
six locally empty and four locally full spheres, so all ten sphere
vertices are local extrema. At each degree-six vertex, $s_v=3$.
Thus \eqref{eq:main} reads $10=2+4(3-1)$, with no ridge saddles.

\section{A medial triangulation in arbitrary dimension}\label{sec:triangulation}\label{sec:carrier}
The following construction extends the medial surface to every dimension.
Equal sphere labels on different ridges remain different occurrences;
Section~\ref{sec:plateaus} treats the resulting flat regions.

\subsection{Construction and topology}
Throughout this section $n\geq2$. For each ridge $K$ introduce a vertex
$r_K$. For each nonempty face $H$ with $\dim H\leq n-3$ introduce a vertex
$x_H$. The following recursive construction defines a simplicial complex
$\mathcal T(P)$.

For a facet $F$, let $C_F$ be the $(n-1)$-simplex on the $n$ vertices
$r_K$ with $K\subset F$. For a nonempty face $H$ of dimension at most
$n-3$, construct a ball $G_H$ in decreasing order of $\dim H$. Its
boundary complex $D_H$ consists of the following pieces and all their
faces:
\begin{enumerate}[leftmargin=*,itemsep=2pt]
\item for each facet $F\supset H$, the simplex
$C_{F,H}=[r_K:H\subseteq K\subset F]$;
\item the already constructed balls $G_J$ for all faces $J\supset H$
with $\dim J=\dim H+1\leq n-3$.
\end{enumerate}
Put $G_H=x_H*D_H$, where $*$ denotes the simplicial join. Finally, take
\begin{equation}\label{eq:Tconstruction}
 \mathcal T(P)=\bigcup_{F\text{ facet}}C_F\ \cup\!
 \bigcup_{v\text{ vertex of }P}G_v.
\end{equation}
For $n=2$ the second union is absent. Shared labels are identified,
and no other identifications are made.

\begin{theorem}[Medial carrier]\label{thm:triangulation}
For every full-dimensional convex simplicial $n$-polytope $P$, $n\geq2$,
the complex $\mathcal T(P)$ is a PL triangulation of $S^{n-1}$.
Each $G_H$ is a PL ball of dimension $n-1-\dim H$, with boundary $D_H$.
The construction depends only on the face lattice of $P$.
\end{theorem}
\begin{proof}
Translate $P$ so that $0\in\inter P$, and take the polar simple polytope
$Q=P^\circ$. Truncate its vertices by small, disjoint cuts to obtain
$Q_\epsilon$. Its boundary is a sphere; each truncation facet is a simplex,
and each surviving old edge has two endpoints indexed by flags $(F,K)$.
Keep these truncation simplices
unsubdivided. Triangulate each truncated old face of $Q$ of dimension
at least two by coning its already triangulated boundary to an interior
vertex. The center of the face dual to $H$ is denoted $x_H$.

Every surviving old edge $e=uv$ of $Q$ is a segment with endpoints
$a=(u,e)$ and $b=(v,e)$. Contract this segment to $r_K$, where $K$ is
dual to $e$. We verify the simplicial link condition
\[
 \lk(a)\cap\lk(b)=\lk(ab).
\]
The vertices at truncation corners adjacent to $a$ belong to the cap
at $u$; those adjacent to $b$ belong to the cap at $v$. These sets
are disjoint. Their common link therefore consists precisely of
chains of centers of old faces containing both $u$ and $v$, equivalently
containing $e$. These are exactly the simplices of $\lk(ab)$.
The same argument remains valid after any other old-edge contractions:
a different old edge cannot be incident to both $u$ and $v$, so its
contracted vertex cannot become a common cap neighbor.

The link condition preserves the PL type of a closed PL manifold in
every dimension \cite[Theorem~1.4]{Nevo}. Thus all these contractions
preserve the PL sphere. On an old face of dimension at least two the
result remains the cone from its interior vertex over its contracted
boundary. The same argument applied to that boundary, inductively on
dimension, shows that it is a PL sphere. The resulting caps and cones
are exactly those in \eqref{eq:Tconstruction}. Since each step is a
simplicial edge contraction, the resulting simplices meet in common
faces; the output is a simplicial complex.
\end{proof}

\begin{corollary}[Explicit simplices]\label{cor:explicit-simplices}
A set of vertices spans a simplex of $\mathcal T(P)$ precisely when it
can be written as
\[
 \{x_{J_1},\ldots,x_{J_k}\}\cup\{r_K:K\in\mathcal R\},
 \qquad J_1\subsetneq\cdots\subsetneq J_k,
\]
where the $J_i$ are nonempty faces of dimension at most $n-3$, every
$K\in\mathcal R$ contains $J_k$ when $k>0$, and all ridges in
$\mathcal R$ lie in one common facet. Either part may be empty; when
$k=0$ there is only the common-facet requirement.
\end{corollary}
\begin{proof}
A simplex in a facet cap consists of ridges in that facet. Each
successive coning step adds a proper subface of the smallest face
already present. Unwinding the construction gives exactly the stated
chains and containments.
\end{proof}

For $n=3$ this is the unreduced medial sphere with every original-vertex
polygon coned to $x_v$. The triangular facet caps remain single
triangles. Thus the new vertices record precisely the cells responsible
for the face terms in the three-dimensional index formula.

\subsection{Sphere labels and the power filtration}
Write $\sigma_K=(c_K,b_K)$ for the coefficients in \eqref{eq:coeff}.
For each added vertex choose positive weights with sum one and put
\begin{equation}\label{eq:face-label}
 \sigma_H=\sum_{K\supset H}w_{HK}\sigma_K,
 \qquad w_{HK}>0,\quad \sum_{K\supset H}w_{HK}=1.
\end{equation}
Equal weights give a specific construction requiring no further
choices once the carrier is fixed. Extend the coefficient map affinely
on every simplex of $\mathcal T(P)$, and use the power function
\begin{equation}\label{eq:face-height}
 h(r_K)=h_o(S_K),\qquad
 h(x_H)=\sum_{K\supset H}w_{HK}h_o(S_K).
\end{equation}
Every sphere on $G_H$ passes through the vertices of $H$, and every
sphere on $C_F$ passes through the vertices of $F$. Lemma~\ref{lem:affine} proves that all these labels are
real spheres, possibly of radius zero.

The carrier and filtration used here differ from the radius filtration
on \v{C}ech and Delaunay complexes studied in \cite{BauerEdelsbrunner}.
Here the weights and the interior point $o$ are part of the filtered model.
Although the ridge comparison orientation is independent of $o$, the
comparisons involving $x_H$ need not be. The results below hold for each fixed choice;
Section~\ref{sec:higher-examples} gives examples with different critical
multiplicities.

\section{Local Morse groups and the index formula}\label{sec:localmorse}
Fix a field $\F$. Initially assume that $h$ takes different values at
the endpoints of every edge of $\mathcal T(P)$. Ties between nonadjacent
vertices can be ordered arbitrarily, since no simplex contains such a
pair. Write $X_{\leq a}$ and $X_{<a}$ for the full subcomplexes on the
corresponding vertex sets. The geometric sublevel sets of a PL function
have the same homotopy types as these simplicial sublevel complexes
between successive vertex levels.

For a vertex $z$, its \emph{lower link} $L_z^-$ is the full subcomplex
of $\lk(z)$ on vertices $y$ with $h(y)<h(z)$. Use augmented reduced
homology, so that $\widetilde H_{-1}(\varnothing;\F)=\F$. Define
\begin{equation}\label{eq:mu-local}
 \mu_j(z)=\dim_\F\widetilde H_{j-1}(L_z^-;\F),\qquad
 I(z)=\sum_{j=0}^{n-1}(-1)^j\mu_j(z)=1-\chi(L_z^-).
\end{equation}
The empty link is understood as the simplicial complex consisting of
the empty face, which is the identity for joins.

\begin{proposition}[Local attachment]\label{prop:attachment}
Adding $z$ attaches $z*L_z^-$ along $L_z^-$. Consequently the relative
homology of this step is $\widetilde H_{j-1}(L_z^-;\F)$ in degree $j$.
If $L_z^-$ is contractible, the inclusion is a homotopy equivalence.
If it is merely acyclic over $\F$, the conclusion is only a homology
isomorphism over $\F$.
\end{proposition}
\begin{proof}
The new simplices are exactly those with highest vertex $z$. Each is
$z*\tau$ for a simplex $\tau$ of the lower link. The cone-pair homology
sequence gives the assertion, including degree zero when the lower
link is empty. The homotopy assertion follows from attaching a cone
along a contractible subcomplex.
\end{proof}

The local attachment principle is standard PL Morse theory. Euler
indices of this type go back to polyhedral critical-point theory
\cite{Banchoff}; for descending links and local attachments see also
\cite{BestvinaBrady,EdelsbrunnerHarer}. Here the additional task is to compute the lower links
from the faces of the original polytope.

\subsection{Factorization at an original face}
For a face $H$ with $0\leq\dim H\leq n-3$, define two complexes:
\begin{align}
 A_H&=(D_H)_{<h(x_H)},\label{eq:Adef}\\
 B_H&=\Delta\{\varnothing\ne J\subsetneq H:
                         h(x_J)<h(x_H)\}.\label{eq:Bdef}
\end{align}
Here $\Delta$ is the order complex for inclusion; its simplices are
chains of the indicated faces. In particular $B_H=\varnothing$ when
$H$ is a vertex. All proper nonempty subfaces of $H$ have added vertices.

\begin{theorem}[Face factorization]\label{thm:factor}
At the vertex $x_H$ one has
\begin{equation}\label{eq:linkfactor}
 \lk(x_H)=D_H*\operatorname{sd}(\partial H),\qquad
 L_{x_H}^-=A_H*B_H.
\end{equation}
Writing $\widetilde\beta_p=\dim_\F\widetilde H_p$, this gives
\begin{equation}\label{eq:mufactor}
 \mu_j(x_H)=
 \sum_{\substack{p,q\geq-1\\p+q=j-2}}
 \widetilde\beta_p(A_H)\widetilde\beta_q(B_H),
\end{equation}
and the face index is
\begin{equation}\label{eq:faceindex}
 I_H:=I(x_H)=(1-\chi(A_H))(1-\chi(B_H)).
\end{equation}
\end{theorem}
\begin{proof}
The simplices containing $x_H$ are obtained by taking a simplex of
$D_H$, adjoining $x_H$, and then adjoining an arbitrary chain of
vertices $x_J$ indexed by proper nonempty subfaces of $H$. Indeed, these
last vertices are exactly the successive cone points of old dual faces
containing $G_H$. Every such chain is allowed in the recursive
construction. This proves the first identity in \eqref{eq:linkfactor}.
Restricting both factors to vertices with smaller height proves the
second identity. The augmented chain complex of a join is the suspension of the tensor
product of the two augmented chain complexes. The K\"unneth formula
over a field therefore gives
\[
 \widetilde H_k(A*B;\F)\cong
 \bigoplus_{p+q=k-1}\widetilde H_p(A;\F)\otimes_\F
                                  \widetilde H_q(B;\F).
\]
Apply this with $k=j-1$. Finally,
$\widetilde\chi(A*B)=-\widetilde\chi(A)\widetilde\chi(B)$ proves
\eqref{eq:faceindex}, also when a factor is empty.
\end{proof}

The splitting into two order directions is closely related to the
horizontal--vertical decomposition for barycentric lower links in
\cite[Proposition~5.7]{NandaTombari}. Formula~\eqref{eq:linkfactor}
is the corresponding calculation for this partially subdivided medial
carrier, whose facet caps have not been subdivided.

\subsection{The formula in arbitrary dimension}
Set $I_K=1-\chi(L_{r_K}^-)$. The ridge term uses its full link in
$\mathcal T(P)$, including the added face vertices.

\begin{theorem}[Evolutope index formula]\label{thm:allindex}
For every fixed edge-generic power filtration as above,
\begin{equation}\label{eq:allindex}
 \boxed{\displaystyle
 \sum_{\dim K=n-2} I_K+
 \sum_{k=0}^{n-3}\ \sum_{\dim H=k}
       (1-\chi(A_H))(1-\chi(B_H))
       =1+(-1)^{n-1}.}
\end{equation}
The second sum is absent for $n=2$. The indices are integers independent
of the coefficient field, although the individual local homology groups
may depend on it.
\end{theorem}
\begin{proof}
Order the vertices by height. By Proposition~\ref{prop:attachment},
the change in Euler characteristic when $z$ is added equals
$1-\chi(L_z^-)$. The sum telescopes from the empty complex to
$\mathcal T(P)\cong S^{n-1}$. Substitute Theorem~\ref{thm:factor} at
every added vertex. Euler characteristic is independent of $\F$.
\end{proof}

Thus, in dimension four the terms are attached to original triangles,
edges, and vertices, and their sum is zero. In dimension five they are
attached to original tetrahedra, triangles, edges, and vertices, and
their sum is two. A formula retaining only neighboring spheres omits
these lower-face contributions.

\subsection{The Morse complex}\label{sec:chain}
Put $M_j=\sum_z\mu_j(z)$ and
$C_j^{\rm M}=\bigoplus_z\widetilde H_{j-1}(L_z^-;\F)$.
\begin{theorem}[Homological Morse complex]\label{thm:morsecomplex}
There is a differential on $C_*^{\rm M}$ which strictly lowers vertex
height and a chain homotopy equivalence
\[
 (C_*^{\rm M},d^{\rm M})\simeq C_*(\mathcal T(P);\F).
\]
The differential depends on choices of linear splittings. In particular,
\begin{equation}\label{eq:newmorsepoly}
 \sum_{j=0}^{n-1}M_jt^j=1+t^{n-1}+(1+t)Q(t),
 \qquad Q(t)\in\mathbb Z_{\geq0}[t].
\end{equation}
\end{theorem}
\begin{proof}
Decompose the simplicial chain groups into blocks according to the
highest vertex of a simplex. The boundary matrix is triangular with
respect to height. Its diagonal block at $z$ is the relative chain
complex of $(z*L_z^-,L_z^-)$.

Over a field, cancel the acyclic pairs within each diagonal block.
Here is the elementary step. Suppose $a$ and $b$ have degrees $q$ and
$q-1$, belong to the same block, and the coefficient of $b$ in
$\partial a$ is $c\ne0$. Replace $b$ by $c^{-1}\partial a$, and
replace every other degree-$q$ generator $x$ by
$x-c^{-1}[\partial x:b]a$. The identity $\partial^2=0$ now splits
off the contractible pair. These changes preserve the filtration:
a new boundary term from a block of height $h(w)$ to one of height
$h(u)$ passes through the cancelled block of height $h(v)$, with
$h(u)\leq h(v)\leq h(w)$. Thus no other diagonal block changes.
Blocks of distinct vertices at the same height are initially uncoupled.
Any path between different blocks contains a strict height decrease,
so cancellations cannot couple such equal-height blocks.

After cancelling all such pairs, the remaining graded vector space is
$C_*^{\rm M}$, and the remaining differential has zero diagonal blocks.
The elementary cancellations give the claimed chain homotopy
equivalence; compare \cite[Proposition~3.8]{Musin2026}.

If $r_j$ is the rank of $d_j^{\rm M}$, then
\[
 M_j=\beta_j(S^{n-1};\F)+r_j+r_{j+1}.
\]
Multiplication by $t^j$ and summation give
\eqref{eq:newmorsepoly}, with
$Q(t)=\sum_{j\geq0}r_{j+1}t^j$.
\end{proof}

This construction is on the spherical carrier. Applying the directed-graph theory of \cite{Musin2026}
directly to the ridge graph computes instead the homology of its
reachability order complex; the bipyramid in Section~\ref{sec:examples}
shows that the two spaces need not have the same homology.

The same filtration can be used in Forman's theory. Choose an acyclic matching
within each highest-vertex block of simplices, pairing only incident
simplices in that block. Their union is acyclic: along a gradient path
the highest vertex cannot increase, so a closed path would have to lie
in a single block. Forman's theory \cite{Forman} therefore applies.
The resulting number of unmatched cells in degree $j$ at $z$ is at
least $\mu_j(z)$. Equality requires a perfect relative matching in that
block and is not automatic. Algebraic cancellation over a field does
not assert the existence of such a perfect combinatorial matching.

\subsection{Equal labels and plateau blocks}\label{sec:plateaus}
Repeated neighboring spheres and symmetric configurations force equal
heights. They should not be split into artificial critical spheres by
a perturbation. The following version needs no genericity assumption.

For a vertex level $a$, let $Z_a$ be the induced complex on vertices
with height exactly $a$. For a connected component $B$ of $Z_a$, let
$N_B$ be the union of the closed simplices of $X_{\leq a}$ that meet
$B$, together with their faces, and put $E_B=N_B\cap X_{<a}$. Define
\begin{equation}\label{eq:blockmu}
 \mu_j(B)=\dim_\F H_j(N_B,E_B;\F),\qquad
 I(B)=\chi(N_B,E_B).
\end{equation}
These are relative groups in ordinary, not reduced, homology.

\begin{theorem}[Plateau Morse theory]\label{thm:plateau}
For arbitrary heights on the fixed medial carrier,
\begin{equation}\label{eq:blockformula}
 \sum_B I(B)=1+(-1)^{n-1},\qquad
 \sum_{B,j}\mu_j(B)t^j=1+t^{n-1}+(1+t)Q(t),\quad Q\geq0.
\end{equation}
There is a chain complex with graded groups
$\bigoplus_B H_j(N_B,E_B;\F)$, differential strictly decreasing the
level $a$, and homology $H_*(S^{n-1};\F)$.
\end{theorem}
\begin{proof}
Every simplex added at level $a$ has a nonempty face in $Z_a$, and all
vertices of that face belong to one connected component $B$.
Modulo $X_{<a}$ its boundary remains in that component's block. Hence
\[
 C_*(X_{\leq a},X_{<a};\F)
 =\bigoplus_{B\subset Z_a}C_*(N_B,E_B;\F).
\]
Apply the diagonal-block cancellations of Theorem~\ref{thm:morsecomplex}
with levels in place of individual vertices. The Euler identity follows
either from this complex or directly by additivity.
\end{proof}

A total-order refinement of a plateau has the same sum of local
indices as $I(B)$; this is the Euler characteristic of its relative
filtration. Its local Morse polynomial can exceed the block polynomial
by $(1+t)Q_B(t)$ with $Q_B\geq0$. Thus cancellation inside a flat region
removes refinement-dependent multiplicities. A plateau is a critical
region of the chosen scalar function; it need not be a single sphere,
because equal power values do not imply equal coefficient pairs.

\subsection{Cellular and PL indices in dimension three}\label{sec:recovery}
The three-dimensional formula \eqref{eq:main} uses a cellular index at
sphere vertices and a boundary-oscillation index for each polygon.
The PL index in \eqref{eq:allindex} uses a particular extension over
those polygons. They agree in total but need not agree pointwise.
The exact discrepancy is useful.

Let $D$ be a polygonal face of a cellulated surface with cyclically
edge-generic boundary heights. Cone it to $x_D$ with height $a_D$
strictly between its smallest and largest boundary heights and
different from every boundary value. Write $s_D$ for the number of
boundary local maxima, and $c_D$ for the number of connected components
of the lower boundary complex at level $a_D$. Define
\begin{equation}\label{eq:transferb}
 b_D=\#\{\text{boundary local minima above }a_D\}
       +\#\{\text{boundary local maxima below }a_D\}.
\end{equation}
For a boundary vertex $z$, let $b_z$ count the incident face corners
counted by \eqref{eq:transferb}.

\begin{proposition}[Index transfer]\label{prop:transfer}
Cone every nontriangular face as above, leaving triangular faces
unsubdivided or coning them in the same way. Let
$I_{\rm cell}(z)=1-r_z/2$ be the surface vertex index from
Section~\ref{sec:surface-index}. Then
\begin{align}
 c_D&=s_D-b_D,\label{eq:cD}\\
 I_{\rm PL}(x_D)&=1-s_D+b_D,\label{eq:face-transfer}\\
 I_{\rm PL}(z)&=I_{\rm cell}(z)-b_z.\label{eq:vertex-transfer}
\end{align}
Consequently the PL Euler formula is exactly the cellular formula
after these local transfers, since $\sum_z b_z=\sum_D b_D$.
\end{proposition}
\begin{proof}
Sweep a threshold around the boundary circle. Each local minimum below
the threshold starts a lower component, and each local maximum below
it merges two components. Since the lower set is nonempty and proper,
\[
 c_D=\#\{\text{minima below }a_D\}
          -\#\{\text{maxima below }a_D\}=s_D-b_D.
\]
The link of $x_D$ is the boundary circle, so its index is $1-c_D$.
At a boundary vertex, coning an incident face inserts one neighbor in
the cyclic link between the two boundary neighbors of that corner.
The number of sign changes increases by two precisely when $z$ is a
boundary local minimum above the cone height, or a boundary local
maximum below it. Otherwise that number is unchanged. This proves
\eqref{eq:vertex-transfer}.
\end{proof}

In particular, pointwise agreement holds if every face center is above
all boundary local minima and below all boundary local maxima. The
arithmetic mean does not always satisfy this separation condition.
For instance, the cyclic values $(0,10,8,9)$ have two local minima and
two local maxima, but their mean $27/4$ lies below the local minimum
$8$. The cellular face index is $-1$, while this cone point has PL
index zero; the missing $-1$ moves to a boundary vertex. Thus a
universal identification of cellular face indices with the Morse
indices of averaged face centers would be incorrect.

The proposition applies to the reduced three-dimensional carrier
$\mathcal E(P)$. One may also cone its triangular caps; their cellular
face indices are zero and the same transfer rule applies. The
unreduced carrier $\mathcal T(P)$ handles the degree-three constant
triangles through the plateau theory of Section~\ref{sec:plateaus}.

\section{Convexity, controlled links, and distinct critical spheres}\label{sec:convexity}
The Morse groups of Section~\ref{sec:localmorse} do not, by themselves,
count distinct spheres. This section uses convexity to construct a
specific interpolation for which that distinction can be controlled.
The weights will generally differ from arithmetic averaging.

Assume throughout that $P\subset\R^n$ is full-dimensional, convex,
simplicial, and sphere-generic. A face $H$ of
dimension $n-3$ has a polygonal link;
write $q_H$ for its number of vertices, and put
\[
 N_3(P)=\#\{H:\dim H=n-3,\ q_H\geq4\}.
\]
The subscript indicates codimension, not the ambient dimension.
A \emph{critical sphere label} means the geometric sphere assigned to
a point or constant-label region with nonzero local Morse homology.
An \emph{original critical sphere} is such a label belonging to the
neighboring family $\{S_K\}$. Criticality always refers to the specified
interpolated power function; it does not mean global emptiness or fullness.

\subsection{Four extrema in every codimension-three link}
\begin{theorem}\label{thm:codimthree}
Let $P\subset\R^n$ be convex, simplicial, and sphere-generic, with
$n\geq3$, and let $o\in\inter P$. If $\dim H=n-3$ and $q_H\geq4$,
the cyclic sequence
$h_o(S_K)$, over ridges $K\supset H$, has at least two strict local
maxima and two strict local minima.
\end{theorem}
\begin{proof}
Choose $p\in\operatorname{relint}H$ and project $x-p$ onto the
three-dimensional space orthogonal to $\operatorname{lin}(H-H)$;
denote the projection by $y(x)$. The quotient tangent cone at $H$ is
pointed and three-dimensional. Choose a linear functional $\ell$
strictly positive on its nonzero rays. The vertices $a_i$ of the link,
in cyclic order, give the vertices
\[
 b_i=y(a_i)/\ell(y(a_i))
\]
of a convex polygon in $\ell=1$. The point
$b_*=y(o)/\ell(y(o))$ is interior to it.

Fix any reference sphere through the vertices of $H$, with power
$\phi_0$. Every other sphere through $H$ has power
$\phi_0(x)-2u\cdot y(x)$ for some vector $u$ in the quotient space.
Put $z_i=\phi_0(a_i)/\ell(y(a_i))$. The sphere associated with
$K_i=H\cup\{a_i\}$ corresponds to the affine function $L_i(b)=2u_i\cdot b$
interpolating $z_{i-1},z_i,z_{i+1}$, and
\[
 h_o(S_{K_i})=\phi_0(o)-\ell(y(o))L_i(b_*).
\]
No four lifted points $(b_i,z_i)$ are coplanar, since that would give a
sphere through the $n-2$ vertices of $H$ and four further vertices.
Lemma~\ref{lem:lifted-ears} gives two strict extrema of each type;
the last formula reverses their order.
\end{proof}

When $q_H=3$, the three neighboring spheres coincide, because their
defining vertex sets are all $H\cup\{a_1,a_2,a_3\}$.

\subsection{A separate saddle sphere for each nontriangular link}
Choose $o$ generically in $\inter P$ so that distinct neighboring spheres
have distinct powers. This excludes only finitely many affine
hyperplanes. For each $H$ counted by $N_3(P)$, let $a_H$ be the second
smallest local minimum of its cyclic ridge-power sequence. Choose a
number $t_H$ just above $a_H$, below the least ridge value in this
cycle that exceeds $a_H$. Every local maximum exceeds a local minimum
other than the smallest one, and hence exceeds $a_H$: its two descending
arcs end at different minima. Thus no components merge before the
second minimum appears. The lower boundary at $t_H$ has exactly two
components, corresponding to the first two minima.
Assign $h(x_H)=t_H$ by positive weights.

For every lower-dimensional face $J$, let
$m_J=\min_{K\supset J}h_o(S_K)$. Choose its height sufficiently close
to $m_J$ from above when the star is nonconstant, and equal to $m_J$
when it is constant. These choices can be made so that
\begin{equation}\label{eq:below-active}
 h(x_J)<t_H\quad\text{whenever }\varnothing\ne J\subsetneq H
 \text{ and }q_H\geq4,
\end{equation}
because $m_J\leq m_H<t_H$ and there are finitely many inequalities.
Thus $A_H$ has two contractible components and
$B_H=\operatorname{sd}\partial H$. The local homology is one-dimensional
in degree $n-2$ and zero in all other degrees.

\begin{lemma}[Separation of the sphere labels]\label{lem:labels-distinct}
For every $H$ counted by $N_3(P)$ the coefficients of its incident
neighboring spheres affinely span the three-dimensional affine space
of all spheres through $H$. For all but finitely many prescribed heights
strictly between the extreme ridge powers, a generic positive convex
combination passes through no original vertex outside $H$.
\end{lemma}
\begin{proof}
Consecutive spheres around a nontriangular link are distinct: equality
would put the $n-2$ vertices of $H$ and four further vertices on one
sphere. The difference of their centers is a
nonzero multiple of the normal to their common facet. The normals of
all facets containing $H$ span the orthogonal complement of
$\operatorname{lin}(H-H)$, which has dimension three. Their coefficient
differences therefore span the full affine space of spheres through $H$.

An additional original contact is a proper affine hyperplane in this
affine space. Apply the final assertion of Lemma~\ref{lem:affine} to these
finitely many contact hyperplanes and the power function. Avoiding its
exceptional levels inside the chosen open height interval gives the
required positive weights.
\end{proof}

\begin{theorem}[Distinct saddle labels]\label{thm:Nsaddles}
For every full-dimensional convex sphere-generic simplicial $n$-polytope, $n\geq3$, there is
a positive-coefficient interpolation on $\mathcal T(P)$ with at least
$N_3(P)$ pairwise distinct additional critical sphere labels. Each is
attached to a different $(n-3)$-face $H$, passes through precisely the
original vertices of $H$, and has local Morse group $\F$ in degree
$n-2$ only. None is an original neighboring sphere. Including the
global minimum and maximum gives at least $N_3(P)+2$ distinct critical
sphere labels.
\end{theorem}
\begin{proof}
The local groups follow from \eqref{eq:below-active} and the join
formula. Lemma~\ref{lem:labels-distinct} makes the contact sets exactly
$H$, which separates these labels from one another and from every
neighboring sphere, the latter having $n+1$ original contacts.
All their heights lie strictly between the global extreme ridge
powers. Positive averaging cannot change these extreme values.
The global minimum has nonzero degree-zero local data, and some
region at the global maximum carries the final top-dimensional
homology. At either extreme every interpolated coefficient has the
unique extreme neighboring-sphere label, since $o$ separates distinct
labels. These give two further, different spheres. Extreme levels can be
plateaus when stars carry a constant label; the appropriate local groups
are the plateau groups of Section~\ref{sec:plateaus}.
\end{proof}

\subsection{Eliminating critical groups on the lower faces}
We now impose the additional condition that all neighboring spheres
are pairwise distinct. It is equivalent, under sphere genericity, to
having no triangular codimension-three links. Indeed, a repeated sphere
has at least three boundary facets among its $n+1$ vertices. Three
such facets meet in an $(n-3)$-face whose link contains a complete
three-cycle, and hence is that cycle. The converse was observed above.
In this case $N_3(P)=f_{n-3}(P)$.

Retain the choices $t_H$ on all $(n-3)$-faces. On every nonempty face
$J$ of dimension at most $n-4$, set
\begin{equation}\label{eq:nearminimum}
 h(x_J)=m_J+\epsilon\,|J|,
\end{equation}
where $|J|$ is its number of vertices. Choose $\epsilon>0$ so small
that all these heights lie inside their ridge-power ranges, below the
$t_H$ of their incident codimension-three faces, and preserve all strict
comparisons between different ridge powers. Positive weights realize
these heights.

\begin{lemma}[Order of the near-minimum heights]\label{lem:height-order}
For sufficiently small $\epsilon$, the following hold.
\begin{enumerate}[label=\textup{(\roman*)},nosep]
\item If $\varnothing\ne I\subsetneq J$ are added faces, then
$h(x_I)<h(x_J)$.
\item For $\dim I\leq n-4$, let $K_I$ be the unique least-power ridge
containing $I$. Then $h(r_{K_I})<h(x_I)<h(r_K)$ for every other ridge
$K\supset I$.
\end{enumerate}
\end{lemma}
\begin{proof}
All positive differences between distinct ridge powers have a positive
minimum. Choose $\epsilon(n-3)$ smaller than that minimum and than the
finitely many gaps needed in \eqref{eq:below-active}. Assertion (ii)
follows. For (i), $m_I\leq m_J$; if both heights use
\eqref{eq:nearminimum}, their order follows from this inequality and
$|I|<|J|$. If $J$ is a prescribed codimension-three face, use
\eqref{eq:below-active}; explicitly,
$m_I\leq m_J\leq a_J<t_J$.
\end{proof}

\begin{lemma}\label{lem:regularlower}
For the interpolation \eqref{eq:nearminimum}, every added vertex of
face dimension at most $n-4$ has zero local Morse groups. The only
critical added vertices are the $N=f_{n-3}(P)$ prescribed points, each
with one generator in degree $n-2$.
\end{lemma}
\begin{proof}
Lemma~\ref{lem:height-order}(ii) leaves exactly one lower ridge
vertex in $D_J$, namely $r_{K_J}$. Part (i) puts every added vertex of
$D_J$ above $x_J$. Hence $A_J$ is a single point, and its join with
$B_J$ is contractible.
\end{proof}

\subsection{Which original spheres are counted}\label{sec:ridgecriterion}
For a ridge $K$, let $\mathcal V_K^-$ consist of the following vertices
of $\lk(r_K)$:
\begin{enumerate}[label=\textup{(\roman*)},nosep]
\item the ridge vertices $r_L$ sharing a facet with $K$ and satisfying
$h_o(S_L)<h_o(S_K)$;
\item the vertices $x_J$ with $\varnothing\ne J\subsetneq K$,
$\dim J\leq n-4$, and $K_J\ne K$;
\item the vertices $x_H$ with $H\subset K$, $\dim H=n-3$, and
$h_o(S_K)>a_H$.
\end{enumerate}
The lower link is exactly the induced complex
\begin{equation}\label{eq:ridgecriterion}
 L_{r_K}^-=\lk(r_K)[\mathcal V_K^-].
\end{equation}
Indeed, (i) is the power comparison, (ii) is
Lemma~\ref{lem:height-order}(ii), and (iii) follows because $t_H$ lies
between $a_H$ and the next ridge value in the cycle. The ridge $K$ is
counted by $R$ precisely when this complex has nonzero reduced homology
over $\F$ in some degree, including degree $-1$.

For fixed generic $o$, this description is independent of the choices
of $t_H$, sufficiently small $\epsilon$, and positive coefficients
realizing the prescribed levels. The added vertices have the fixed
local groups of Lemma~\ref{lem:regularlower}; hence the entire Morse
vector and $R$ are constant within this adapted class. This conclusion concerns changes of the weights at a fixed point $o$;
the comparisons defining $K_J$ and $a_H$ use that point.

\subsection{Bounding a ridge multiplicity}
The next lemma is what permits passage from generator counts to
counts of original, geometrically distinct spheres.

\begin{lemma}\label{lem:ridgemultiplicity}
For the interpolation above and $n\geq4$, every ridge vertex satisfies
\begin{equation}\label{eq:ridgebound}
 \mu_{n-3}(r_K)\leq n-2.
\end{equation}
\end{lemma}
\begin{proof}
Put $m=n-1$ and label the vertices of $K$ by $1,\ldots,m$. The link
of $r_K$ has two cap simplices with vertices $p_i^+$ and $p_i^-$,
$1\leq i\leq m$, corresponding to the other ridges of the two incident
facets. Its remaining vertices are $u_J=x_J$ for nonempty proper
subsets $J\subset K$. A simplex involving added vertices consists of
a chain of such subsets together with cap vertices of one sign whose
indices do not belong to the largest subset in the chain.

Call a vertex lower if its height is less than $h(r_K)$.
Lemma~\ref{lem:height-order} gives two closure rules: a lower $u_J$
forces all $u_I$ with $\varnothing\ne I\subsetneq J$ to be lower;
a lower $p_i^\pm$ forces all $u_J$ with
$\varnothing\ne J\subseteq K\setminus\{i\}$ and $|J|\leq m-2$
to be lower. In the second case $m_J\leq h(p_i^\pm)<h(r_K)$. In particular
$K_J\ne K$, since otherwise $h(r_K)=m_J\leq h(p_i^\pm)<h(r_K)$.
Lemma~\ref{lem:height-order}(ii) now gives $h(u_J)<h(r_K)$.

If no singleton vertex is lower, these closure rules imply that the
lower link is empty, and the desired group is zero. Assume otherwise.
In the lower link take the union $Y$ of the closed stars of its lower
singleton vertices $u_{\{j\}}$. This covers every simplex except
possibly the full cap simplices. A proper cap face has a missing index
$j$ and belongs to the star of $u_{\{j\}}$; a chain simplex belongs
to the star of any singleton in its smallest subset. The omitted full
caps, if present, attach along their entire boundaries and have
dimension $m-1$. They do not change homology in degree $m-3$.

For a set $S$ of lower singleton indices, let $Y_S$ be the
intersection of their closed stars. A simplex lies in $Y_S$ if it is
a chain simplex whose smallest subset contains $S$, or a cap simplex
whose indices are disjoint from $S$.

If $1\leq|S|\leq m-2$ and the intersection is nonempty, the closure
rules imply that $u_S$ is lower: use the first rule for a chain simplex
and the second for a cap simplex. Adjoining $u_S$ preserves membership
in the intersection, so $Y_S$ is a cone. If $|S|=m-1$, the same holds
when $u_S$ is lower. Otherwise no chain simplex occurs, and the
intersection consists of the lower ones among $p_i^+,p_i^-$, where
$\{i\}=K\setminus S$. These two vertices are not adjacent. The
intersection of all $m$ stars is empty. Let $\mathcal N_K$ be the nerve. It has at most $m$ vertices and lies
in $\partial\Delta^{m-1}$, because the intersection of all $m$ stars is
empty. The Mayer--Vietoris spectral sequence of the star cover is
\[
 E^1_{p,q}=\bigoplus_{|S|=p+1}H_q(Y_S;\F)
 \ \Longrightarrow\ H_{p+q}(Y;\F),
\]
with $d^1$ the alternating sum of inclusion maps. Every nonempty
intersection has zero homology in positive degree, so only the row
$q=0$ survives. Let $D_*$ denote that row, with differential $d^1$.
Sending each component class to the corresponding nerve simplex gives
a surjective chain map $D_*\to C_*(\mathcal N_K;\F)$.
Its kernel $\mathcal K_*$ is supported only in degree $m-2$: an extra
generator is the difference of the two isolated cap components in an
$(m-1)$-fold intersection. Both components map to the same class in
each connected lower-order intersection, so that difference is a
$d^1$-cycle. The exact sequence
\[
 0\longrightarrow\mathcal K_*\longrightarrow D_*
 \longrightarrow C_*(\mathcal N_K;\F)\longrightarrow0
\]
therefore gives, since the kernel has zero homology in degrees
$m-3$ and $m-4$,
\[
 \widetilde H_{m-3}(Y;\F)\cong
 \widetilde H_{m-3}(\mathcal N_K;\F).
\]
When $m=3$, the construction first gives an isomorphism in ordinary
$H_0$. The map preserves the augmentation, so it also induces the
claimed isomorphism in reduced $H_0$. Thus this case uses the same
convention as \eqref{eq:mu-local}.
Finally, a complex on at most $m$ vertices has
$\widetilde\beta_{m-3}\leq\binom{m-1}{m-2}=m-1$:
its reduced cycles form a subspace of the cycles of the full simplex.
The bound is attained by the $(m-3)$-skeleton of that simplex; sharpness
for actual adapted ridge links is discussed in
Section~\ref{sec:adapted-examples}.
Since $\mu_{n-3}=\widetilde\beta_{m-3}(L^-)$, this proves
\eqref{eq:ridgebound}.
\end{proof}

For $n=4$ the argument is especially transparent. A lower cap vertex
or lower edge-center vertex is adjacent to at least one lower
original-vertex center. There are only three original vertices in
$K$, so its lower link has at most three components and $\mu_1\leq2$.

\subsection{A lower bound for distinct original critical spheres}
\begin{proof}[Proof of Theorem~\ref{thm:distinctbound}]
Use the prescribed $t_H$ and the near-minimum heights. All added local
groups are those of Lemma~\ref{lem:regularlower}. First let $n\geq4$.
Let $m_-=M_0\geq1$ and $m_+=M_{n-1}\geq1$; these count distinct minimum
and maximum ridge vertices, since no added vertex is an extremum.
Indeed, a lower link has nonzero reduced homology in degree $-1$
exactly when it is empty, and in degree $n-2$ exactly when it is the
whole link sphere. For the latter assertion, a nonzero top-dimensional
cycle in a triangulated sphere must contain every facet, by propagation
across their common codimension-one faces.
Write $b_{n-3}$ and $b_{n-2}$ for the total original-ridge multiplicities in
degrees $n-3$ and $n-2$, respectively. The Morse complex gives
\[
 N+b_{n-2}=M_{n-2}\leq M_{n-3}+M_{n-1}-1=b_{n-3}+m_+-1.
\]
An extremum has no group in degree $n-3$, while every other original
critical sphere contributes at most $n-2$ by
Lemma~\ref{lem:ridgemultiplicity}. Hence
\[
 N+1\leq b_{n-3}+m_+\leq(n-2)(R-m_--m_+)+m_+
       \leq(n-2)(R-2)+1.
\]
The last step uses $m_+-1\leq(n-2)(m_-+m_+-2)$, since $m_-\geq1$. This proves \eqref{eq:Rbound}. When $n=3$, all $N$ added points are
index-one saddles, so the surface identity gives
$M_0+M_2=M_1+2\geq N+2$. Its extrema are distinct original spheres,
giving the same bound. Lemma~\ref{lem:labels-distinct} separates the
$N$ additional labels from all original ones, proving
\eqref{eq:totalbound}.
\end{proof}

\subsection{Preserving global empty and full spheres}
There is a second useful choice of interpolation, which need not be
the near-minimum choice used in Theorem~\ref{thm:distinctbound}.

\begin{proposition}\label{prop:globalpreserve}
Every globally empty neighboring sphere has larger power at $o$ than
every globally full neighboring sphere. If neighboring spheres are
pairwise distinct, positive interpolation weights can be chosen so
that all the globally empty spheres remain PL maxima and all the
globally full spheres remain PL minima on $\mathcal T(P)$.
\end{proposition}
\begin{proof}
For an empty sphere $S$ and a full sphere $S'$, the affine function
$\phi_S-\phi_{S'}$ is nonnegative at every vertex of $P$. It is not
identically zero under sphere genericity. It is therefore strictly
positive at every interior point.

For each added face $H$, put $m_H=\min_{K\supset H}h(S_K)$ and
$M_H=\max_{K\supset H}h(S_K)$. Require $h(x_H)$ to lie above every
full-sphere value in that star and below every empty-sphere value in
the star. These requirements have a common open interval inside
$(m_H,M_H)$. Indeed, a full sphere has a strictly higher adjacent ridge
sphere within this star, and an empty sphere has a strictly lower one;
the first part separates the two classes. Choose each height in that
interval. All cap neighbors and all added neighbors of an original
full sphere are then higher, and those of an empty sphere are lower.
\end{proof}

The two constructions solve different requirements. Their lower bounds
must not be combined without checking that their height inequalities
can be satisfied simultaneously.

\section{Examples and limits of the interpolation}\label{sec:higher-examples}
\subsection{The bipyramid and octahedron}
For the bipyramid of Section~\ref{sec:examples}, the unreduced carrier
has two constant triangular regions. At the centroid
$o=(6/5,1,1/5)$, arithmetic sphere-coefficient averaging and plateau
blocks give
\[
 (M_0,M_1,M_2)=(2,3,3),\qquad
 (\operatorname{rank}d_1^{\rm M},\operatorname{rank}d_2^{\rm M})=(1,2).
\]
The reference point matters for this interpolation. For the same
bipyramid and the same arithmetic coefficient averages, exact
computation gives
\[
\begin{array}{c|c}
o&(M_0,M_1,M_2)\\\hline
(1659/1000,1219/1000,3/500)&(2,2,2)\\
(97/250,533/250,101/500)&(2,1,1)\\
(1069/500,661/1000,-457/1000)&(1,0,1)
\end{array}
\]
All three points are interior. In the last case one globally full
sphere is no longer a PL minimum; in the middle case two globally
empty spheres are no longer PL maxima. Their intrinsic ridge-graph
types have not changed. This illustrates the need for the choice of
weights in Proposition~\ref{prop:globalpreserve}.

For the octahedron of Section~\ref{sec:octa}, arithmetic averaging at
$o=0$ gives $(4,6,4)$ with differential ranks $(3,3)$. At these stated
reference points, the three bipyramid saddle generators and the six
octahedral saddle generators occur at the added original-vertex
centers. Their sphere labels are additional members of the
interpolated family.

If some geometric hypotheses guarantee $M_0,M_2\geq2$ on a spherical
surface carrier, then $M_1=M_0+M_2-2\geq2$ and the total Morse
multiplicity is at least six. This counts generators. Distinct saddle
locations, and still more distinct neighboring spheres, require
additional hypotheses. A single critical region can contribute
several generators.

\subsection{An exact family in dimensions two through five}
Consider the asymmetric cross-polytope
\begin{equation}\label{eq:crosspoly}
 P_\alpha=\conv\{\alpha_i e_i,-e_i:1\leq i\leq n\},\qquad
 \alpha_i=10^{i-1},\quad o=0.
\end{equation}
A ridge omits precisely one axis $i$ and chooses one endpoint on each
other axis. Its neighboring simplex includes both endpoints on axis
$i$. Substitution in the sphere equation gives
\[
 b_K=-\alpha_i,\qquad h(r_K)=-\alpha_i.
\]
If a face $H$ uses a set $J$ of axes, equal-weight averaging gives
\begin{equation}\label{eq:crossheight}
 h(x_H)=-\frac{1}{n-|J|}\sum_{i\notin J}\alpha_i.
\end{equation}
Thus every comparison is rational and no center calculation is needed
to compute the filtration. Adjacent heights are distinct for $2\leq n\leq9$. Indeed, sums of
at most nine distinct powers of ten have only digits zero or one;
an equality between a ridge value and a nontrivial average, or between
the averages of nested faces, would require a digit between two and
nine in a position where such a sum has digit at most one. Different ridge spheres are distinct as well: a sphere
containing both endpoint pairs on different axes would force two
different values of $b$. This also proves that no $n+2$ vertices are
cospherical.

Computing the lower-link homology over $\F_2$ gives the following
Morse counts:
\[
\begin{array}{c|cccc}
 n&2&3&4&5\\\hline
 (M_0,\ldots,M_{n-1})&(2,2)&(4,6,4)&(8,12,12,8)&(16,32,24,22,16).
\end{array}
\]
In dimension four the neighboring-sphere vertices contribute
$(8,0,0,8)$, added original-edge vertices contribute $(0,12,4,0)$,
and added original-vertex points contribute $(0,0,8,0)$. Their index
sums are respectively $0,-8,8$, giving zero.
In dimension five the index sums from ridge, triangle, edge, and vertex
labels are respectively $32,-40,20,-10$, again totaling $2$.

\subsection{Restrictions valid for a fixed interpolation}
Let $H$ have dimension $k$, and put $d=n-2-k$, so $D_H$ is a PL
$d$-sphere. Suppose the incident ridge powers are not all equal and
the interpolation is edge-generic. Since $h(x_H)$ is a strictly positive
average, both its lower boundary complex $A_H$ and its upper boundary
complex $U_H$ are nonempty and proper. Simplicial Alexander duality (see \cite{BjornerTancer}) gives
\begin{equation}\label{eq:alexander-face}
 \widetilde\beta_p(A_H)=\widetilde\beta_{d-p-1}(U_H),
 \qquad 0\leq p\leq d-1.
\end{equation}
Indeed, the complement of the lower induced subcomplex in $|D_H|$
deformation retracts onto the upper induced subcomplex by normalizing
the barycentric coordinates of its upper vertices. In particular,
$A_H$ has no reduced homology in degrees $-1$ or $d$.

For $k\geq1$, $B_H$ is an induced subcomplex of the sphere
$\operatorname{sd}\partial H\cong S^{k-1}$. Its top reduced Betti number
is one if $B_H$ is the whole sphere, and zero otherwise. The join formula
therefore has the useful consequences
\begin{align}
 \mu_1(x_H)&=
 \begin{cases}
 \widetilde\beta_0(A_H),& B_H=\varnothing,\\
 0,&B_H\ne\varnothing,
 \end{cases}\label{eq:bottom-local}\\
 \mu_{n-2}(x_H)&=
 \begin{cases}
 \widetilde\beta_0(U_H),& B_H=\operatorname{sd}\partial H,\\
 0,&\text{otherwise}.
 \end{cases}\label{eq:top-local}
\end{align}
For a vertex $H$, the empty complex is also
$\operatorname{sd}\partial H$, so the augmented convention covers this
case. All local groups at such a nonconstant added vertex lie in
degrees $1,\ldots,n-2$.

For example, in dimension four an original edge $H$ has $D_H\cong S^1$
and $B_H$ is a subset of its two endpoints. If $A_H$ has $c$ components,
then $x_H$ contributes $c-1$ generators in degree one when both endpoint
heights are higher, in degree two when both are lower, and no generators
when one endpoint is higher and the other lower. This is an explicit
constraint on the possible edge contributions.

There is a limit to conclusions based on convexity alone when the
weights are free. Fix $H$ with a nonconstant ridge star and prescribe
$h(x_H)$ strictly between its least and greatest ridge powers. For
every proper nonempty $J\subset H$, the range of powers in the ridge
star of $J$ contains that of $H$. Positive weights can consequently
place $h(x_J)$ independently on either side of $h(x_H)$. Thus every
induced subcomplex of $\operatorname{sd}\partial H$ can occur as $B_H$
within the allowed class of interpolations. Arithmetic averaging fixes these choices.

\subsection{Unbounded homology at an original vertex}
Even in dimension three, convexity and arithmetic averaging allow
arbitrarily large $\widetilde\beta_0(A_v)$. To see this, take a regular
$2s$-gon $b_i=(\cos i\theta,\sin i\theta)$, with $\theta=\pi/s$ and
$s\geq2$. Let $v=0$ and
\[
 a_i=r_i(b_i,1),\qquad 2r_i=z_0+\delta(-1)^i>0,
 \qquad P=\conv\{0,a_1,\ldots,a_{2s}\}.
\]
The tangent section at $v$ is the regular polygon. For the reference
power $|x|^2$ the lifted heights are $z_i=2r_i$. The interpolating plane
through three consecutive lifted points has value at the polygon center
\[
 L_i(0)=z_0-\delta\frac{1+\cos\theta}{1-\cos\theta}(-1)^i.
\]
For $o=(0,0,t)$ with $t>0$ small, the neighboring powers therefore
alternate above and below their arithmetic mean. The lower boundary
complex consists of $s$ isolated vertices, so
$\widetilde\beta_0(A_v)=s-1$. For $s=2$ the factor is one, as expected.
Small generic perturbations of the $a_i$ make $P$ simplicial and
sphere-generic while preserving these strict inequalities, the cyclic order in the tangent
polygon, and this Betti number. After perturbation the tangent section at $v$ is still a strictly convex $2s$-gon close to the regular one. Consequently one cannot divide a total
face multiplicity by a dimension-only constant to count distinct face
spheres. The controlled degree and location in
Theorem~\ref{thm:distinctbound} are essential.

\subsection{Examples of the adapted interpolation}\label{sec:adapted-examples}
We now apply the construction of Section~\ref{sec:convexity} to four
polytopes. The table below gives the number of critical original spheres,
the total number of critical labels, and the Morse vector over $\F_2$.
The powers, interpolation weights, and homology groups are computed
exactly.

The first three examples use
$P=\conv\{\alpha_i e_i,-e_i\}$ with
$\alpha=(1,2,3,5,7)$ truncated to the appropriate dimension. The fourth
is the free sum of two planar pentagons, one in each coordinate plane:
\[
\begin{split}
 A&=((3,0),(1,3),(-2,2),(-3,-1),(1,-2)),\\
 B&=((8,0),(4,4),(-2,6),(-6,0),(0,-4)).
\end{split}
\]
The reference points used, in the order of the table, are
\[
 \frac{(-63,104,64)}{359},\quad
 \frac{(28,16,245,67)}{418},\quad
 \frac{(-32,163,17,101,456)}{461},\quad
 \frac{(303,66,-434,406)}{438}.
\]
The exact results are
\begin{center}
\begin{tabular}{@{}lrrrrl@{}}
\toprule
Polytope & $N$ & bound for $R$ & actual $R$ & total labels & $M_j$\\
\midrule
3-cross-polytope & 6 & 8 & 8 & 14 & $(4,6,4)$\\
4-cross-polytope & 24 & 14 & 22 & 46 & $(1,17,24,8)$\\
5-cross-polytope & 80 & 29 & 58 & 138 & $(1,0,65,80,16)$\\
Free sum of pentagons & 35 & 20 & 32 & 67 & $(1,26,35,10)$\\
\bottomrule
\end{tabular}
\end{center}
The local constant in Lemma~\ref{lem:ridgemultiplicity} is in fact sharp
in every dimension $n\geq4$. In an asymmetric cross-polytope with
distinct positive $\alpha_i$, the globally full spheres are those
whose defining simplex contains both endpoints of the axis with
largest $\alpha_i$. Choose, among them, the sphere with greatest power
at a generic $o$. Every cap neighbor is higher. In every incident
four-cycle the prescribed center is above both local minima, hence
above this sphere. On the other hand, every proper subface of its
ridge admits a lower full sphere by changing a free sign, so all its
added face vertices of dimension at most $n-4$ are lower. Its lower
link is therefore the barycentric subdivision of the $(n-4)$-skeleton
of an $(n-2)$-simplex, with reduced Betti number $n-2$ in degree $n-4$.
Thus the local multiplicity bound is attained in every dimension
$n\geq4$.

\bigskip
\noindent\textit{AI use statement.}
ChatGPT (OpenAI, GPT-6) was used under the author's direction to assist
with proof development and checking, literature searches, manuscript
drafting and revision, and the preparation of computational code and
figures. The author directed the work and takes full responsibility
for the mathematical arguments, computations, references, and final
manuscript.

\bigskip
\noindent Oleg R. Musin\\
School of Mathematical and Statistical Sciences\\
University of Texas Rio Grande Valley\\
One West University Boulevard, Brownsville, TX 78520, USA\\
\textit{E-mail:} \href{mailto:oleg.musin@utrgv.edu}{oleg.musin@utrgv.edu}

\medskip
\noindent Version 1, 28 December 2026
\end{document}